\documentclass[11pt,reqno]{amsart}
\usepackage{amssymb,microtype}
\usepackage[hidelinks]{hyperref}
\hypersetup{pdftitle={Nonconvex Chebyshev sets in real Hilbert spaces},
  pdfauthor={Ilia Bardamov and Yury Skvortsov},pdflang={en},
  pdfkeywords={Chebyshev set, nearest point, metric projection, Hilbert space}}

\newtheorem{theorem}{Theorem}[section]
\newtheorem{proposition}[theorem]{Proposition}
\newtheorem{lemma}[theorem]{Lemma}
\newtheorem{corollary}[theorem]{Corollary}
\numberwithin{equation}{section}
\newcommand{\R}{\mathbb R}
\newcommand{\N}{\mathbb N}
\newcommand{\ip}[2]{\langle #1,#2\rangle}
\newcommand{\norm}[1]{\lVert #1\rVert}
\newcommand{\dist}{\operatorname{dist}}
\newcommand{\supp}{\operatorname{supp}}

\title[Nonconvex Chebyshev sets in real Hilbert spaces]
      {Nonconvex Chebyshev sets\\in real Hilbert spaces}
\author{Ilia Bardamov}
\address{\textnormal{Ilia Bardamov}, Lomonosov Moscow State University, Russia.}
\email{bardamoff5125@gmail.com}
\author{Yury Skvortsov}
\address{\textnormal{Yury Skvortsov}, Lomonosov Moscow State University, Russia.}
\email{iura.skvortsov2@gmail.com}
\date{}

\begin{document}
\begin{abstract}
We construct two nonconvex Chebyshev sets. The first lies in the
nonseparable real Hilbert space $\ell^2(\R\times\R;\R)$ and the second
in the separable real Hilbert space $\ell^2(\N;\R)$, both with their
standard norms. Each set has bounded open convex complement.
It follows that every infinite-dimensional real Hilbert space contains a
nonconvex Chebyshev set.
\end{abstract}
\maketitle

\section{Introduction}

A subset $A$ of a real Hilbert space $H$ is \emph{Chebyshev} if for
every $x\in H$ there is exactly one $p\in A$ with
\[
  \norm{x-p}=\dist(x,A):=\inf_{a\in A}\norm{x-a}.
\]
The projection theorem gives this property for every nonempty closed
convex set. The Bunt--Motzkin theorem gives the converse in Euclidean
spaces. In infinite dimensions, weak closedness of a Chebyshev set
suffices for convexity. Efimov and Stechkin, and independently Klee,
asked whether every Chebyshev set in a Hilbert space is convex
\cite{efimov,klee}. Fletcher and Moors survey the problem \cite{fletcher}.

The distinction between an inner product space and its completion is
essential here. Johnson's construction, with Jiang's correction,
gives a nonconvex Chebyshev set in $c_{00}$ with its Euclidean norm
\cite{jiang,johnson}. Its closure in $\ell^2$ fails to have the
Chebyshev property \cite{closure}.
Asplund showed that a Hilbert space containing any nonconvex
Chebyshev set also contains one whose complement is bounded and convex.
He called sets of the latter kind \emph{Klee caverns}
\cite[Section~6]{asplund}. We construct two such sets directly.

\begin{theorem}\label{thm:main}
Each of the real Hilbert spaces $\ell^2(\R\times\R)$ and $\ell^2(\N)$
contains a nonempty norm-closed nonconvex Chebyshev set $A$.
In each case $H\setminus A$ is a bounded open convex set containing
the open unit ball.
\end{theorem}

Section~\ref{sec:geometry} gives a common formula for the metric
projection. Section~\ref{sec:nonsep} proves the first assertion by
assigning a coordinate to the negative part of each vector.
Section~\ref{sec:sep} proves the second by testing membership in balls
whose centers lie in successive orthogonal summands. At each interior
point a failed test requires a component of size bounded below, so
Bessel's inequality forces the tests to stop. The same tests enter a
weighted midpoint estimate that makes the potential convex.

\section*{AI declaration}
We used artificial intelligence in constructing both examples and in drafting
the manuscript. The authors take responsibility for the content of this paper.

\section{From a function on the ball to a nearest point}\label{sec:geometry}

Write $B=\{u:\norm{u}\le1\}$, $S=\{u:\norm{u}=1\}$, and
$B^\circ=\{u:\norm{u}<1\}$. For a function $f$ on a convex set and
endpoints $v,w$, write
\[
  \Delta f=\tfrac12\bigl(f(v)+f(w)\bigr)-f\bigl((v+w)/2\bigr).
\]
The endpoints will be specified whenever the domain is a product.
For a real number $t$, put $t_+=\max(t,0)$ and $t_-=\max(-t,0)$.

\begin{proposition}\label{prop:geometry}
Let $H$ be a nonzero real Hilbert space. Suppose that $F\colon B\to
[0,\infty)$ is bounded, convex and norm-continuous, with $F(0)=0$.
Assume the following two properties.
\begin{enumerate}
\item For distinct $v,w\in S$, one has $\Delta F>0$.
\item For every $u\in B^\circ$ there are $e\in S$ and $t>0$ such that
$a=u+te\in S$, $F(a)=F(u)$, and
$\displaystyle\lim_{h\to0}\frac{F(u+he)-F(u)}{h}=0$.
\end{enumerate}
Define
\begin{equation}\label{eq:dual}
 W(x)=\max_{u\in B}\{\ip{x}{u}-F(u)\},\qquad A=\{x:W(x)\ge1\}.
\end{equation}
The maximum has exactly one maximizer on $S$, denoted by $N(x)$.
The set $A$ is a nonempty norm-closed nonconvex Chebyshev set.
Its complement is a bounded open convex set containing $B^\circ$.
The metric projection onto $A$ is given by
\begin{equation}\label{eq:nearest}
 P_A(x)=
 \begin{cases}
 x,&W(x)\ge1,\\
 x+(1-W(x))N(x),&W(x)<1.
 \end{cases}
\end{equation}
\end{proposition}

\begin{proof}
The sublevel sets of $F$ are norm-closed convex subsets of $H$, hence
weakly closed. The ball is weakly compact, so the maximum in
\eqref{eq:dual} is attained. If $u\in B^\circ$ is a maximizer,
differentiating along the direction in property~(2) gives
$\ip{x}{e}=0$. Thus $a$ is also a maximizer. Two distinct maximizers
on $S$ would, by property~(1), give a strictly larger value at their
midpoint. This proves the assertion about $N(x)$.

The supremum of the affine functions in \eqref{eq:dual} is convex
and $1$-Lipschitz. With $M=\sup_B F$, evaluation at $x/\norm{x}$
for $x\ne0$ gives
\[
 \norm{x}-M\le W(x)\le\norm{x},\qquad W(0)=0.
\]
Hence $\{W<1\}$ is open and convex, contains $B^\circ$, and lies in
the open ball of radius $1+M$. For every $e\in S$, the two points
$\pm(1+M)e$ belong to $A$ while their midpoint does not. This proves
closedness, nonemptiness and nonconvexity of $A$.

Suppose $d=1-W(x)>0$. The Lipschitz bound gives
$\norm{y-x}\ge d$ for all $y\in A$. Evaluating at $N(x)$ gives
$W(x+dN(x))\ge W(x)+d=1$. If $y\in A$ and $\norm{y-x}=d$,
let $v$ be a maximizer at $y$. Then
\[
 1\le W(y)=\ip{x}{v}-F(v)+\ip{y-x}{v}
 \le W(x)+d\norm{v}\le1 .
\]
Equality forces $v=(y-x)/d\in S$, and $v$ is a maximizer at $x$.
Therefore $v=N(x)$. For $x\in A$, the distance is zero and only $x$
attains it.
\end{proof}

In particular, $A$ is the union, over all $n\in S$, of the closed
half-spaces $\{x:\ip{x}{n}\ge1+F(n)\}$. In both spaces of
Theorem~\ref{thm:main}, $A$ fails to be weakly closed. Indeed, for an
orthonormal sequence $(e_j)$ one has $(1+M)e_j\in A$ and
$(1+M)e_j\rightharpoonup0\notin A$.

\section{The nonseparable example}\label{sec:nonsep}

Let $I=\R\times\R$ and $H=\ell^2(I;\R)$. Its unit vectors
$(e_i)_{i\in I}$ form an uncountable orthonormal family.
Consider the set of possible coordinate weights
\[
 \mathcal W=\{w:I\to[0,\infty):\textstyle\sum_i w_i\le1\}.
\]
Sums of nonnegative families are suprema of their finite subsums.
Each $w\in\mathcal W$ has countable support, since
$\{i:w_i\ge1/m\}$ contains at most $m$ elements. Each belongs to
$B$, and a sequence of coordinates and values encodes it. Hence
$|\mathcal W|\le|\R|^{\aleph_0}=|\R|$. Choose an injection
$b:\mathcal W\to\R$. For each $w$ choose $t_w\in\R$ such that
$\sigma(w)=(b(w),t_w)\notin\supp w$. Define
\[
 c_{\sigma(w)}=w\quad(w\in\mathcal W),\qquad
 c_i=-e_i\quad(i\notin\sigma(\mathcal W)).
\]
Thus $\norm{c_i}\le1$, and $c_i=w$ holds precisely at $i=\sigma(w)$.

For $u\in B$ write $p_i(u)=(u_i)_+$, $n_i(u)=(u_i)_-$, and
$w_i(u)=n_i(u)^2$. In particular $w(u)\in\mathcal W$. Set
\begin{equation}\label{eq:uncountable}
 L_*(p,w)=\sum_{i\in I}p_i^2\norm{w-c_i}^2,\qquad
 F(u)=100\norm{n(u)}^2+L_*(p(u),w(u)).
\end{equation}
Here $0\le L_*\le4\norm{p}^2$ and $F(0)=0$. Both $p$ and $n$ are
contractions, and $\norm{w(u)-w(v)}\le2\norm{u-v}$ on $B$.
The functions $\norm{w-c_i}^2$ are uniformly $4$-Lipschitz in $w$
on $B$. Together with
$\sum_i|p_i^2-p_i'^2|\le\norm{p-p'}\norm{p+p'}$, this proves norm
continuity of $F$.

\begin{lemma}\label{lem:uncountable}
The function in \eqref{eq:uncountable} is convex on $B$. If
$v,w\in S$ and $\Delta F=0$, then $v=w$.
\end{lemma}

\begin{proof}
Use endpoints $u,v$ and midpoint $z$. Let $P,T$ be the half-sum
and half-difference of $p(u),p(v)$, and $Q,D$ the corresponding
quantities for $w(u),w(v)$. Put $\eta=Q-w(z)$ and $d=\sum_i\eta_i$.
Convexity of the negative part gives
\[
 \eta_i\ge\tfrac14(n_i(u)-n_i(v))^2,\qquad
 \norm{D}^2\le4d,\qquad \norm{\eta}\le d .
\]
For the middle bound, factor the difference of the two squares
defining $D_i$ and use $n_i(u)+n_i(v)\le2$. Since $0\le p(z)\le P$
coordinatewise and $\norm{P}\le1$, the Lipschitz estimate above gives
$L_*(p(z),w(z))\le L_*(P,Q)+4d$.

For scalars $s,h$ and vectors $a,b$ let
\[
 J=\tfrac12\bigl((s+h)^2\norm{a+b}^2+(s-h)^2\norm{a-b}^2\bigr)
       -s^2\norm{a}^2 .
\]
Expansion gives two useful forms of the same identity,
\begin{align}
 J&=\norm{ha+2sb}^2+(h^2-3s^2)\norm{b}^2,\label{eq:product1}\\
 J&=\norm{sb+2ha}^2+h^2\norm{b}^2-3h^2\norm{a}^2.\label{eq:product2}
\end{align}
Apply \eqref{eq:product1} with $s=P_i$, $h=T_i$, $a=Q-c_i$,
$b=D$ and sum over $i$. Relative to $L_*(P,Q)$ the gap is at least
$-3\norm{P}^2\norm{D}^2\ge-12d$. The gap of $\norm{n}^2$ is
exactly $d$, so $\Delta F\ge(100-12-4)d=84d$. Continuity gives
convexity from midpoint convexity.

If $\Delta F=0$, then $d=0$ and $n(u)=n(v)$. In each coordinate
either both entries are nonnegative or they are equal and negative.
Consequently $p(z)=P$ and the weight $w=w(u)=w(v)=w(z)$ is fixed.
Now $\Delta F=\sum_i T_i^2\norm{w-c_i}^2$. The endpoints can differ
only at $i=\sigma(w)$, where both entries are nonnegative. For unit
endpoints that entry is determined by the remaining coordinates.
\end{proof}

Finally let $u\in B^\circ$ and $i=\sigma(w(u))$. We have $u_i\ge0$.
Increasing $u_i$ until the sphere is reached keeps $n$ and $w$ fixed.
The only varying term in $L_*$ has coefficient $\norm{w-c_i}^2=0$.
If $u_i>0$, $F$ is locally constant along $e_i$. If $u_i=0$, a
change to $-h$, $h>0$ small, keeps $p$ fixed, adds $h^2e_i$ to $w$,
and increases $\norm{n}^2$ by $h^2$. The change in $F$ is at most
$104h^2$ in absolute value. Thus the two-sided derivative along $e_i$
vanishes. Proposition~\ref{prop:geometry} proves the first assertion
of Theorem~\ref{thm:main}.

\section{The separable example}\label{sec:sep}

Work in $H=\R\oplus\bigoplus_{j\ge1}L^2(0,1)$, with
$u=(z_0,z_1,\ldots)$. Let $a_0(q)=e_0$, the positive scalar unit
vector. For $j\ge1$ let $a_j(q)$ have entry $\mathbf1_{(0,q)}$ in
block $j$ and zero elsewhere, for $0\le q\le1$. Our test at stage
$j$ is membership in the closed ball
\begin{equation}\label{eq:ball-test}
\begin{aligned}
 K_j(q)&=\{u:\norm{u-a_j(q)}^2\le1+\norm{a_j(q)}^2\}\\
       &=\{u:2\ip{u}{a_j(q)}\ge\norm{u}^2-1\}.
\end{aligned}
\end{equation}
On $S$ the test asks for a nonnegative component along $a_j(q)$.
For $j\ge1$, $K_j(0)=B$.

\subsection{Choosing a direction by testing balls}

Put $\delta_N=2^{-(N+1)}$ for $N\ge0$. Let $V_N$ consist of the
vectors $v$ of norm at most two orthogonal to every $a_j(t)$ with
$j\ge1$ and $0<t\le\delta_N$. Each $w$ of norm at most two is the
limit of vectors $v_N\in V_N$. Indeed, keep its scalar entry and set
all functional entries equal to zero on $(0,\delta_N)$. The squared
error is $\sum_{j\ge1}\int_0^{\delta_N}|w_j(s)|^2\,ds\to0$.
Define the nonnegative convex function of $u$
\[
 b_{j,v}(t,u)=\tfrac18
 [2\ip{u-a_j(t)}{v}-\norm{v}^2-1-\norm{a_j(t)}^2]_+ .
\]
The expression inside the brackets equals
$\norm{u-a_j(t)}^2-1-\norm{a_j(t)}^2-\norm{u-a_j(t)-v}^2$.
Thus, for $u\in B$, all $b_{j,v}(q,u)$ vanish exactly when
$u\in K_j(q)$. To detect a strict failure, approximate $u-a_j(q)$
by the vectors $v_N$ above.

Starting with $r_{-1}=1$, set $r_j(u)=R_j(r_{j-1}(u),u)$, where
\begin{equation}\label{eq:selectors}
 R_j(q,u)=
 \sup_{\substack{N\ge0,\ v\in V_N\\0\le t\le1}}
 \frac{\delta_N}{2}\big[b_{j,v}(t,u)^4-(q-t)^2\big]_+^2 .
\end{equation}
The fourth power compensates exactly for the square-root dependence of
the indicator on its endpoint. In fact $\norm{a_j(q)-a_j(t)}^2\le|q-t|$,
with equality for $j\ge1$. Since $\norm v\le2$ and $\norm{a_j(t)}\le1$,
the defining formula gives
\[
 |b_{j,v}(t,u)-b_{j,v}(q,u)|
   \le\tfrac68\norm{a_j(t)-a_j(q)}\le\sqrt{|t-q|}.
\]
If $b_{j,v}(q,u)=0$, every term for that normal vanishes in
\eqref{eq:selectors}. If it is positive, take $t=q$. This proves the
exact test, including at the endpoints of the parameter interval,
\begin{equation}\label{eq:exact}
 R_j(q,u)=0\quad\Longleftrightarrow\quad u\in K_j(q).
\end{equation}
On $B$ we have $0\le b_{j,v}\le1$, so each term is at most
$\delta_N/2$. For $j\ge1$ and $q\le\delta_N$,
$\ip{a_j(q)}{v}=0$ and $2\ip{u}{v}-\norm v^2\le\norm u^2\le1$,
so $b_{j,v}(q,u)=0$. Hence $0\le r_j\le r_{j-1}$, also at $j=0$.

Fix $u\in B^\circ$. Whenever a test fails, \eqref{eq:ball-test} gives
$|\ip{u}{e}|>(1-\norm{u}^2)/2$ for the unit vector
$e=a_j(q)/\norm{a_j(q)}$. The successive directions are orthogonal,
so Bessel's inequality gives a first successful test $m$. Put
$q_*=r_{m-1}(u)>0$ and $e=a_m(q_*)/\norm{a_m(q_*)}$. For $y=u+he\in B$,
\begin{equation}\label{eq:line}
 r_i(y)=r_i(u)\ (i<m),\qquad 0\le r_i(y)\le h^2\ (i\ge m).
\end{equation}
For $i<m$ we have $m>0$. By induction the input parameter is fixed.
Terms with $\delta_N\ge q_*$ stay fixed since $v\perp e$. All other
terms are at most $q_*/2$ at both points, whereas $r_i(u)\ge q_*>0$.
The supremum is therefore unchanged. At $m$ every positive part in
\eqref{eq:selectors} vanishes at $u$. In the variable $u$ the function
$b_{j,v}$ is $1/2$-Lipschitz and $b_{j,v}^4$ is $2$-Lipschitz on $B$.
Since $\delta_N/2\le1/4$, this gives $r_m(y)\le h^2$, and monotonicity
gives the rest of \eqref{eq:line}. The exit $a$ on the ray $u+\R_+e$
has positive $e$-component. Both $u$ and $a$ belong to $K_m(q_*)$, so
the whole segment does. All parameters are constant there by
\eqref{eq:exact} and \eqref{eq:line}.

\subsection{A convex potential}

For $z\in L^2(0,1)$ use the nonnegative quadratic form
\begin{equation}\label{eq:loss}
 L(q,z)=\int_0^1(s-q)_+^2 z(s)^2\,ds
  +\int_{(0,1)^2}(q-\max(s,t))_+^2(z(s)-z(t))^2\,ds\,dt .
\end{equation}
Its kernel is $\R\mathbf1_{(0,q)}$ for $q>0$ and $\{0\}$ at $q=0$.
Indeed, a kernel element vanishes above $q$ and, by the second integral
and Fubini, is constant almost everywhere below $q$. Put $L_0=0$ and
$L_j(u)=L(r_{j-1}(u),z_j)$ for $j\ge1$. With $\tau=10^{-4}$ set
\begin{equation}\label{eq:series}
 E_j=12(r_j+r_j^2+L_j)+r_j^2\norm{z_j}^2,\qquad
 F=\sum_{j\ge0}\tau^j E_j .
\end{equation}

To see how a midpoint gap changes when $q$ varies, treat $q$ and $q^2$
as independent coordinates $(s,t)$. Replacing $-(q-\xi)^2$ in
\eqref{eq:selectors} by $-t+2\xi s-\xi^2$ gives a jointly convex
function $G_j(s,t,u)$, since $b_{j,v}(\xi,\cdot)^4$ is convex. Its
square is jointly convex as well. On $[0,1]^2\times B$ the positive
part is at most three. Hence $0\le G_j\le9/4$, and $G_j,G_j^2$ are
uniformly Lipschitz there. In the two real coordinates both Lipschitz
constants are at most $40$ for the sum norm.

For the loss and the last term of $E_j$ the corresponding jointly
convex functions are
\[
 L(s,z)+9(s^2-t),\qquad s^2\norm z^2+3(s^2-t).
\]
Indeed, apply \eqref{eq:product2} to each integrand in \eqref{eq:loss}.
Each scalar weight at the midpoint is at most its endpoint average,
and its half-difference is bounded by $|s_+-s_-|/2$. Thus the gap is
at least $-3(|s_+-s_-|/2)^2$ times the squared unweighted midpoint
factor. The integral of those squares is at most $3\norm{\bar z}^2$,
since $\iint(z(x)-z(y))^2\,dx\,dy=2\norm z^2-2(\int z)^2$.
Adding $9s^2$ covers the resulting error. The same identity with
weight $s$ gives the correction $3s^2$ for the last term. The two
displayed functions are respectively $24$- and $8$-Lipschitz in
$(s,t)$ on the unit domains, since the squared weights of $L$ are
$2$-Lipschitz. The bound $0\le L(s,z)\le3\norm z^2$ gives continuity
in the block variable by polarization. The parameters are
continuous by induction, so uniform convergence of \eqref{eq:series}
gives a bounded continuous $F\ge0$. At the origin every ball test
passes and every block is zero, so $F(0)=0$.

For endpoints in $B$ put $d_i=|\Delta r_i|+|\Delta(r_i^2)|$,
so $d_{-1}=0$. In each jointly convex function above, replacing the
averages of its two parameter coordinates by their values at the
midpoint costs at most its Lipschitz constant times $d_i$ for parameter
$r_i$. Therefore $\Delta r_j,\Delta(r_j^2),\Delta L_j\ge-40d_{j-1}$
and $\Delta(r_j^2\norm{z_j}^2)\ge-8d_j$. Using $x=|x|-2x_-$ for the
first two gaps gives $\Delta(r_j+r_j^2)\ge d_j-160d_{j-1}$. Hence
$\Delta E_j\ge4d_j-2400d_{j-1}$. Since
$\sum_{j\ge0}\tau^jd_{j-1}=\tau\sum_{j\ge0}\tau^jd_j$, we obtain
\begin{equation}\label{eq:weighted}
 \Delta F\ge(4-2400\tau)\sum_{j\ge0}\tau^j d_j .
\end{equation}
The coefficient is positive, so $F$ is convex by continuity.

\subsection{The flat segment and strictness on the sphere}

At $u\in B^\circ$ use $m,e,a$ from \eqref{eq:line}. With parameters
fixed, moving along $e$ preserves all block costs. Only block $m$ moves,
$r_m=0$, and its changing component lies in the kernel of \eqref{eq:loss}
if $m>0$. Thus $F$ is constant on $[u,a]$. On either side of $u$,
\eqref{eq:line} bounds each change in $r_i$ and $r_i^2$ by $h^2$,
since the tail starts at zero. The change in $L_i$ is at most $6h^2$
by the Lipschitz bound in its parameter, and the change in
$r_i^2\norm{z_i}^2$ is at most $h^2$. Consequently
$|F(u+he)-F(u)|\le97h^2/(1-\tau)$. This gives the two-sided
derivative required in Proposition~\ref{prop:geometry}.

Suppose distinct $v,w\in S$ have $\Delta F=0$. By \eqref{eq:weighted}
each $r_i$ and its square have zero gap. The variance identity gives
the same parameter at $v,w$ and their midpoint $u$. The remaining
terms are nonnegative quadratic forms with fixed parameters. Their
gaps are one quarter of their values on the block differences, so
all those values must vanish. Take the first zero $m$ at $u\in B^\circ$.
For $i<m$ the factor $r_i^2>0$ forces the block differences to vanish.
For $i>m$ use $\ker L(0,\cdot)=\{0\}$. In block $m$ only the direction
$e$ remains, by the kernel formula or because $m=0$ is scalar. Thus
$v-w\in\R e$. Both endpoints pass the same test $m$, so both have
nonnegative $e$-component by \eqref{eq:ball-test}. Their equal norms
and identical perpendicular components then give $v=w$, a contradiction.

Proposition~\ref{prop:geometry} now applies. The separable
infinite-dimensional block space $H$ has a countable orthonormal basis,
so its isometry with real $\ell^2(\N)$ gives the second assertion of
Theorem~\ref{thm:main}.

\section{Other Hilbert spaces and the formal proofs}

\begin{corollary}
Every infinite-dimensional real Hilbert space contains a nonempty
norm-closed nonconvex Chebyshev set.
\end{corollary}

\begin{proof}
In a given Hilbert space choose an orthonormal sequence, and let $H_0$
be its closed span. By Theorem~\ref{thm:main} there is a nonconvex
Chebyshev set $A_0$ in $H_0$, since $H_0$ is isometric to $\ell^2(\N)$.
Then $A=A_0\oplus H_0^\perp$ is closed and nonconvex. For
$u\in H_0$, $v\in H_0^\perp$, its unique nearest point to $u+v$ is
$P_{A_0}(u)+v$, by the Pythagorean identity.
\end{proof}

\subsection*{Formal proofs}
The two Lean~4.19.0 projects, their dependency manifests and build
instructions are included in the ancillary file \texttt{lean-proofs.zip}.
The project repository is
\href{https://github.com/iuraskvortsov/chebyshev-hilbert-lean}{\texttt{chebyshev-hilbert-lean}}.
The nonseparable existence theorem is stated in \texttt{Counterexample.lean}
and the separable one in \texttt{SeparableProof.lean}. Both quantify over
all centers and use the standard Hilbert norm.

In the separable project, \texttt{SeparableBallSelectors.lean} proves the
exact test \eqref{eq:exact}. In \texttt{SeparablePotential.lean},
\texttt{direct\_series} proves convergence of the series \eqref{eq:series}
defining the potential. In \texttt{SeparableWeighted.lean}, \texttt{weighted\_midpoint}
proves \eqref{eq:weighted}. The exported proof terms of both existence
theorems were independently checked with Nanoda~0.4.13.

\end{document}